\documentclass[11pt]{article}
\usepackage{amsmath}
\usepackage[colorlinks=true]{hyperref}
 \hypersetup{urlcolor=blue, citecolor=blue}

\usepackage{amssymb}

\makeatletter
\renewcommand{\@begintheorem}[2]{\begin{trivlist}
\item[\hspace{\labelsep}{\bf \mbox{~~~}#1\ #2.}]}
\renewcommand{\@opargbegintheorem}[3]{\begin{trivlist}
\item[\hspace{\labelsep}{\bf \mbox{~~~}#1\ #2 {\rm (#3).}}]}
\renewcommand{\@endtheorem}{\end{trivlist}}
\makeatother

\newtheorem{theorem}{Theorem}
\newtheorem{corollary}{Corollary}
\newtheorem{lemma}{Lemma}
\newtheorem{proposition}{Proposition}
\newtheorem{conjecture}{Conjecture}
\newtheorem{problem}{Problem}
\newtheorem{definition}{Definition}
\newtheorem{remark}{Remark}
\newtheorem{notation}{Notation}

\if0
\newtheorem{theorem}{Theorem}[section]

\newtheorem{lemma}[theorem]{Lemma}
\newtheorem{proposition}{Proposition}

\newtheorem{definition}[theorem]{Definition}

\fi

\begin{document}

\begin{center}{\Large \noindent \bf Arbitrary matrix coefficient assignment by state feedback \\ for block matrix linear control systems with multiple block inputs}
\end{center}

\bigskip

\centerline{\scshape Vasilii Zaitsev}
\medskip
{\footnotesize
 \centerline{Udmurt State University}
      \centerline{426034 Izhevsk, Russia, e-mail: verba@udm.ru}
}

\bigskip

\begin{abstract}
For block matrix linear control systems, necessary and sufficient conditions have been established for arbitrary matrix coefficient assignment for the characteristic matrix polynomial by state feedback, in cases where the number of block columns in the control matrix is greater than one.
\end{abstract}


\medskip


\section{Introduction}

Let  $\mathbb{K}=\mathbb{R}$ or $\mathbb{K}=\mathbb{C}$; $\mathbb{K}^n\!:=\{x=\mathrm{col}(x_1,\ldots,x_n): x_i\in\mathbb{K},\;i=\overline{1,n}\}$; $M_{r,q}(\mathbb{K})$ is a space of $r\times q$-matrices with elements of $\mathbb{K}$, $M_r(\mathbb{K}):=M_{r,r}(\mathbb{K})$; $I_r\in M_r(\mathbb{K})$ is the identity matrix; $J_r:=\{\vartheta_{ij}\}\in M_r(\mathbb{K})$ where $\vartheta_{ij}=1$ for $j=i+1$ and $\vartheta_{ij}=0$ for $j\ne i+1$; $\chi(A,\lambda)$ is the characteristic polynomial of a matrix $A\in M_r(\mathbb{K})$.

Consider a linear control system 
\begin{equation}\label{0-010}
\dot x=F x + G u.
\end{equation}
Here $x\in\mathbb{K}^n$ is a state vector, $u\in\mathbb{K}^m$ is a control vector, $F\in M_n(\mathbb{K})$, $G\in M_{n,m}(\mathbb{K})$. 
Suppose that the control in system \eqref{0-010} has the form of linear state feedback (LSF):
\begin{equation}\label{0-020}
u=Qx.
\end{equation}
Here $Q\in M_{m,n}(\mathbb{K})$. The closed-loop system has the form
\begin{equation}\label{0-030}
\dot x= (F+GQ)x, \quad x\in \mathbb{K}^{n}.
\end{equation}

The classical problem of eigenvalue spectrum assignment for system \eqref{0-010} by LSF \eqref{0-030} is as follows. Let an arbitrary set $\sigma=\{\lambda_1,\ldots,\lambda_n\}\subset\mathbb{C}$ of numbers $\lambda_1,\ldots,\lambda_n\in \mathbb{C}$ be given (if $\mathbb{K}=\mathbb{R}$, then the set $\sigma$ should be a set of real type, that is invariant under the complex conjugation operation). One needs to construct a gain matrix $Q\in M_{m,n}(\mathbb{K})$ such that the eigenvalue spectrum of the closed-loop system \eqref{0-030} coincides with the pregiven set $\sigma$.
The spectrum $\sigma$ is one-to-one determined by the coefficients $\gamma_i\in\mathbb{K}$, $i=\overline{1,n}$, of the characteristic polynomial
\begin{equation}\label{0-070}
\chi(F+GQ,\lambda)=\lambda^n+\gamma_1\lambda^{n-1}+\ldots+\gamma_{n-1}\lambda+\gamma_n 
\end{equation}
of the matrix $F+GQ$ of system \eqref{0-030}. Therefore, the eigenvalue spectrum assignment problem for system \eqref{0-010} by LSF \eqref{0-020} is equivalent to the problem of assigning arbitrary coefficients of the characteristic polynomial \eqref{0-070} in the following formulation.
\begin{definition}\label{def-01}
It is said that, for system \eqref{0-010}, the problem of {\it arbitrary coefficient assignment (ACA) for the characteristic polynomial (CP) by LSF  is resolvable}, if for any $\gamma_i\in \mathbb{K}$, $i=\overline{1,n}$, there exists a gain matrix $Q\in M_{m,n}(\mathbb{K})$  such that the characteristic polynomial $\chi(F+GQ,\lambda)$ of the matrix  $F+GQ$ of system \eqref{0-030} satisfies equality \eqref{0-070}.
\end{definition}

For system \eqref{0-010}, the problem of ACA for CP by LSF has been solved in \cite{Popov_1964} for $\mathbb{K}=\mathbb{C}$ and in \cite{Wonham_1967} for $\mathbb{K}=\mathbb{R}$. The following proposition was proven.

\begin{proposition}\label{prop-01}
\it
The following statements are equivalent.

$1.$ $\mathrm{rank}\, [G,FG,\ldots,F^{n-1}G]=n$.

$2.$ For arbitrary $\gamma_i\in\mathbb{K}$, $i=\overline{1,n}$, there exists $Q\in M_{m,n}(\mathbb{K})$ such that the matrix $F+GQ$ is similar to the matrix
\begin{equation}\label{0-080}
\Phi=\left[\begin{matrix}
0 & 1 & 0 & \ldots & 0 \\
0 & 0 & 1 & \ldots & 0 \\
\vdots & \vdots & \vdots & \ddots & \vdots  \\
0 & 0 & 0 & \ldots & 1 \\
-\gamma_n & -\gamma_{n-1} & -\gamma_{n-2} & \ldots & -\gamma_1
\end{matrix} \right].
\end{equation}
\end{proposition}

The matrix \eqref{0-080} is a companion matrix of the polynomial
\begin{equation*}
\varphi(\lambda)=\lambda^n+\gamma_1\lambda^{n-1}+\ldots+\gamma_{n-1}\lambda+\gamma_n.
\end{equation*}
The following equality holds: $\chi(\Phi,\lambda)=\varphi(\lambda)$. A matrix of the form \eqref{0-080} is also called {\it a lower Frobenius matrix}.

This work is devoted to the study of the above problem for systems of a more general form. Let $s\in\mathbb{N}$ be given. 
Consider a  linear control system with block matrix coefficients with $s\times s$-blocks:
\begin{gather}\label{0-100}
\dot x= Fx+Gu,  \\
\label{0-110}
{F}=\begin{bmatrix}
{F}_{11} &  \ldots & {F}_{1n} \\
\vdots &  & \vdots  \\
{F}_{n1} &  \ldots & {F}_{nn} 
\end{bmatrix}, \quad
{G}=\begin{bmatrix}
{G}_{11} &  \ldots & {G}_{1m} \\
\vdots &  & \vdots  \\
{G}_{n1} &  \ldots & {G}_{nm} 
\end{bmatrix}.
\end{gather}
Here $x\in \mathbb{K}^{ns}$ is a state vector, $u \in \mathbb{K}^{ms}$ is a control vector; $F_{ij}, G_{j\alpha}\in M_{s}(\mathbb{K})$, $i,j=\overline{1,n}$, $\alpha=\overline{1,m}$.
Suppose that the control in system \eqref{0-100}, \eqref{0-110} is a LSF control:
\begin{equation*}
u=Qx.
\end{equation*}
Here $Q=\{Q_{\alpha\beta}\}\in M_{ms,ns}(\mathbb{K})$, $Q_{\alpha\beta}\in M_s(\mathbb{K})$,
$\alpha=\overline{1,m}$, $\beta=\overline{1,n}$. The closed-loop system has the form
\begin{equation}\label{0-130}
\dot x= (F+GQ)x, \quad x\in \mathbb{K}^{ns}.
\end{equation}

We would like to study a generalization of the problem of assigning eigenvalue spectrum (or problem of ACA for CP) by LSF to block matrix systems.  
Let a matrix polynomial be given
\begin{equation}\label{0-160}
\Psi(\lambda)=I_s \lambda^n + \Gamma_{1} \lambda^{n-1} + \ldots + \Gamma_{n-1} \lambda + \Gamma_{n}, \quad I_s, \Gamma_i\in M_s(\mathbb{K}), \quad i=\overline{1,n}.
\end{equation}
Using polynomial \eqref{0-160}, we construct the block companion matrix $\Theta\in M_{ns}(\mathbb{K})$ associated to this polynomial:
\begin{equation}\label{0-170}
\Theta=\left[\begin{matrix}
0 & I_s & 0 & \ldots & 0 \\
0 & 0 & I_s & \ldots & 0 \\
\vdots & \vdots & \vdots & \ddots & \vdots  \\
0 & 0 & 0 & \ldots & I_s \\
-\Gamma_n & -\Gamma_{n-1} & -\Gamma_{n-2} & \ldots & -\Gamma_1
\end{matrix} \right].
\end{equation}
We will call such a matrix {\it a block lower Frobenius matrix}.
The following definition was presented in \cite{Zaitsev-2024,Zaitsev-Kim-2025}.

\begin{definition}\label{def-02} 
We say that, for system \eqref{0-100}, \eqref{0-110}, the problem of {\it arbitrary matrix coefficient assignment (AMCA) for the characteristic matrix polynomial (CMP) by linear state feedback (LSF) is resolvable} if for any $\Gamma_i\in M_s(\mathbb{K})$, $i=\overline{1,n}$, there exists a gain matrix $Q\in M_{ms,ks}(\mathbb{K})$  such that the closed-loop system \eqref{0-130} is reducible by some change of variables $z=Sx$ to the system 
\begin{equation*}%\label{0-180}
\dot z=\Theta z, \quad z\in\mathbb{K}^{ns},
\end{equation*}
with the matrix \eqref{0-170}, that is the matrix $F+GQ$ of the system \eqref{0-130} is similar to the matrix \eqref{0-170}: $S(F+GQ)S^{-1}=\Theta$.
\end{definition}

If $s=1$, then the problem of AMCA for CMP by LSF  formulated in Definition~\ref{def-02} is more general than the problem of ACA for CP by LSF formulated in Definition \ref{def-01} (see \cite[Remark 1]{Zaitsev-2024}). So, we are considering a generalization of the problem of eigenvalue spectrum assignment by LSF to systems with block matrix coefficients. 

Let us describe the results obtained earlier. Let $s \geqslant 1$ and let $m = 1$. 
The following statement was proved in \cite{Leang_Shieh_1982,Leang_Shieh_1983} (for $\mathbb{K}=\mathbb{R}$; it is also true for $\mathbb{K}=\mathbb{C}$).
\begin{proposition}\label{prop-02}
\it
Let $m=1$.
The following statements are equivalent.

$1.$ 
\begin{equation}\label{072}
{\rm rank}\,[{G},{F}{G},\ldots,{F}^{n-1}{G}]=ns.
\end{equation}

$2.$ There exists a transformation $z=Sx$ that reduces the system  \eqref{0-100}, \eqref{0-110} to the 
 system 
\begin{gather}\label{300}
\dot z=\mathcal{F}z+\mathcal{G}u,\\
\label{310}
\mathcal{F}=\left[\begin{matrix}
0 & I_s & 0 & \ldots & 0 \\
0 & 0 & I_s & \ldots & 0 \\
\vdots & \vdots & \vdots & \ddots & \vdots  \\
0 & 0 & 0 & \ldots & I_s \\
-\Delta_n & -\Delta_{n-1} & -\Delta_{n-2} & \ldots & -\Delta_1
\end{matrix} \right], \quad
\mathcal{G}=\left[\begin{matrix} 0  \\ 0 \\ \vdots \\ 0 \\ I_s \end{matrix} \right].
\end{gather}
Here $z\in \mathbb{K}^{ns}$, $u \in \mathbb{K}^{s}$; matrices of systems \eqref{0-100}, \eqref{0-110} and \eqref{300}, \eqref{310} are related by the expressions $\mathcal{F}=SFS^{-1}$, $\mathcal{G}=SG$; and $\Delta_i\in M_s(\mathbb{K})$, $i=\overline{1,n}$ are some matrices.
\end{proposition}
It is evident that, by choosing appropriate gain matrices, one can assign arbitrary block entries to the last block row of the matrix $\mathcal{F} + \mathcal{G}\mathcal{Q}$. Thus, the following statement follows from Proposition \ref{prop-02}.
\begin{proposition}\label{prop-03}
\it
Let $m=1$. Suppose that condition \eqref{072} holds. Then, for system \eqref{0-100}, \eqref{0-110}, the problem of AMCA for CMP by LSF is resolvable.
\end{proposition}

Note that, in Proposition \ref{prop-03}, the necessity of condition \eqref{072} does not
follow from the Proposition~\ref{prop-02} and proving the necessity requires additional research.

Results of \cite{Leang_Shieh_1983} was used in problems 
of block partial fraction expansion \cite{Leang_Shieh_1986,Leyva_Ramos_1991}, cascade decomposition \cite{Leang_Shieh_1985}, eigenvalue assignment \cite{Shafai_1987,Shafai_1988}, eigenstructure assignment \cite{Yaici_2014}, and in some applied problems \cite{Hinkkanen_2015,Nail_2018,Bekhiti-2025}.

In the papers \cite{Zaitsev_2021, Zaitsev-2024, Zaitsev-Kim-2025, Zaitsev-JMS-2025}, the problem of AMCA for CMP by linear static output feedback was studied, and in the papers \cite{Zaitsev-vestnik-2025, Zaitsev-imi-2025} this problem was studied for bilinear block systems when the system coefficients have a special form.

The main objective of this work is to generalize Proposition \ref{prop-03} to the case where $m>1$, and to prove the necessity of the conditions stated therein. This question was raised in \cite[Remark 2]{Zaitsev-Kim-2025}. In the case where $s=1$ and $m>1$, this result is well-known: this statement is Proposition \ref{prop-01}, and the conditions are both sufficient and necessary. Here, this statement will be proven for $m>1$ and $s>1$. So, the main result generalizes Proposition \ref{prop-03} to the case $m>1$ and Proposition \ref{prop-01} to the case $s>1$. To the best of our knowledge, a proof of this statement for the case where $m>1$ and $s>1$ has not yet been given in the widely known literature. The result obtained does not require any additional assumptions regarding the commutativity of the blocks of the matrices, their non-singularity, or the multiplicity of the eigenvalues of the matrix $\Theta$. The proof of sufficiency is constructive.
%--------------------------------------
\section{Main Results}

Consider system \eqref{0-100}, \eqref{0-110}, and let $m\in\mathbb{N}$ be arbitrary.

\begin{theorem}\label{teo-1}
\it
The following statements are equivalent.

$1.$
\begin{equation}\label{400}
{\rm rank}\,[{G},{F}{G},\ldots,{F}^{n-1}{G}]=ns.
\end{equation}

$2.$ For system \eqref{0-100}, \eqref{0-110}, the problem of AMCA for CMP by LSF is resolvable.
\end{theorem}

\section{Proof of sufficiency}

\subsection{Auxiliary reasoning}

Denote $N=ns$, $M=ms$. For every positive integer $\ell$ we put
\begin{equation*} %\label{500}
\mathcal{C}_{\ell}(F,G):=[G,FG,\ldots,F^{\ell-1}G].
\end{equation*}

Condition \eqref{400} takes the form ${\rm rank}\,\mathcal{C}_n(F,G)=N$. Consequently, the pair $(F,G)$ is completely controllable.
Let ${\rm rank}\, G=r$. We have $r\leqslant ms$. Denote by
$$k_1\geqslant k_2\geqslant\cdots\geqslant k_r>0$$ the controllability indices of
the system \eqref{0-100}, \eqref{0-110} \cite[Ch. 3, Definition 4.1, p.~283]{Antsaklis}. Then (see 
\cite[(4.55), p.~284]{Antsaklis}),
\begin{equation*}%\label{510}
\sum_{i=1}^{r}k_i=N=ns.
\end{equation*}

Furthermore, for any $\ell\in\mathbb{N}$, the following equality holds:
\begin{equation*}
{\rm rank}\,\mathcal{C}_{\ell}(F,G)
=
\sum_{i=1}^{r}\min\{\ell,k_i\}.
\end{equation*}

Therefore, condition \eqref{400} is equivalent to the equality
$\sum_{i=1}^{r}\min\{n,k_i\}=\sum_{i=1}^{r}k_i$,
which, in turn, is equivalent to the inequality
\begin{equation*}%\label{530}
k_1\leqslant n.
\end{equation*}

Thus,
\begin{equation*}%\label{540}
1\leqslant k_i\leqslant n,
\qquad i=1,\ldots,r,
\end{equation*}
and
$\sum_{i=1}^{r}k_i=ns$.
In particular,
$$
ns=\sum_{i=1}^{r}k_i\leqslant nr,
$$
from which it follows that
\begin{equation*}%\label{550}
r\geqslant s.
\end{equation*}

\begin{lemma}\label{lem-1}
\it
Let $\Theta \in M_N(\mathbb{K})$ be an arbitrary block lower Frobenius matrix, i.e., a matrix of the form \eqref{0-170}, where $N=ns$.
Let the positive integers $k_1, \ldots, k_r$ satisfy the conditions
\begin{equation}\label{560}
\sum_{i=1}^r k_i = ns, \quad \max\limits_{1\leqslant i \leqslant s} k_i \leqslant n.
\end{equation}
Then, there exist row vectors
\begin{equation}\label{570}
\xi_1, \ldots, \xi_r \in (\mathbb{K}^N)^T:=M_{1,N}(\mathbb{K})
\end{equation}
such that the following $N$ row vectors form a basis for the space $(\mathbb{K}^N)^T$:
\begin{equation}\label{600}
\begin{aligned}
&\xi_1, \; \xi_1 \Theta, \ldots, \xi_1 \Theta^{k_1-1}, \\
&\xi_2, \; \xi_2 \Theta, \ldots, \xi_2 \Theta^{k_2-1}, \\
& \ldots \ldots \ldots \ldots \ldots \ldots, \\
&\xi_r, \; \xi_r \Theta, \ldots, \xi_r \Theta^{k_r-1}.
\end{aligned}
\end{equation}
\end{lemma}

\emph{Proof.}
Consider the matrix
$$E=\left[\begin{matrix} I_s & 0 & \cdots & 0 \end{matrix} \right] \in M_{s,N}(\mathbb{K}).$$
Due to the special form of the matrix $\Theta$, we have
\begin{equation*}%\label{610}
\begin{aligned}
E & =\left[\begin{matrix} I_s & 0 & \cdots & 0 \end{matrix} \right], \\
E\Theta & = \left[\begin{matrix} 0 & I_s  & \cdots & 0 \end{matrix} \right], \\
& \vdots \\
E\Theta^{n-1} & = \left[\begin{matrix} 0 & 0  & \cdots & I_s \end{matrix} \right].
\end{aligned}
\end{equation*}
Hence,
\begin{equation}\label{615}
\left[
\begin{matrix}
E \\
E \Theta \\
\vdots \\
E\Theta^{n-1}
\end{matrix}
\right]=I_{N}.
\end{equation}
Let $e_1, \ldots, e_s$ denote the rows of the matrix $E$. It follows from equality \eqref{615} that there exists a basis for the space $(\mathbb{K}^N)^T$ consisting of $s$ chains of length $n$:
\begin{equation*}%\label{620}
e_i, e_i \Theta, \ldots, e_i \Theta^{n-1}, \quad i=1,\ldots,s.
\end{equation*}
We will show that the lengths of these chains can be redistributed while preserving the linear independence of all the vectors contained within them.

Step 1.

Suppose that in a certain basis there are two chains of lengths $a$ and $b$:
\begin{equation}\label{625}
\xi,\xi\Theta,\ldots,\xi\Theta^{a-1}, \qquad \eta,\eta\Theta,\ldots,\eta\Theta^{b-1},
\end{equation}
where $a\geqslant b+2$, $b\geqslant 1$.
Let us show that they can be replaced by chains of lengths $a-1$ and $b+1$:
\begin{equation*}%\label{627}
\xi,\xi\Theta,\ldots,\xi\Theta^{a-2}, \qquad \sigma,\sigma\Theta,\ldots,\sigma\Theta^{b},
\end{equation*}
where
\begin{equation}\label{630}
\sigma=\eta+\tau \xi \Theta^{a-b-1}, \quad \tau \in \mathbb{K}.
\end{equation}
Indeed, for $0 \leqslant j < b$, from \eqref{630}, we have:
\begin{equation}\label{640}
\sigma \Theta^{j} = \eta \Theta^{j} + \tau \xi \Theta^{a-b-1+j}.
\end{equation}
We have $a-b-1+j\leqslant a-2$. Consequently, all the terms added on the right-hand side of \eqref{640} belong to the linear span of the vectors of the truncated first chain:
$$
{\rm span}\,\{\xi,\xi\Theta,\ldots,\xi\Theta^{a-2}\}.
$$
For the last vector of the second chain we obtain
\begin{equation*}%\label{650}
\sigma \Theta^{b} = \eta \Theta^{b} + \tau \xi \Theta^{a-1}.
\end{equation*}
Let $D(\tau)$ be the determinant of the matrix whose rows consist of the new basis vectors, together with all the unchanged vectors from the remaining chains. By subtracting the appropriate linear combinations of the rows of the first chain from the rows in \eqref{640}, we obtain
$$
D(\tau) = D_0 + \tau D_1.
$$
Here, $D_1$ is equal to the determinant of the original basis matrix, up to a sign. Therefore, $D_1 \neq 0$. The determinant $D_0$ is equal to the determinant of a matrix in which the rows \eqref{625} have been replaced by
\begin{equation*}
\xi,\xi\Theta,\ldots,\xi\Theta^{a-2}, \qquad \eta,\eta\Theta,\ldots,\eta\Theta^{b},
\end{equation*}
therefore, $D_0$ does not depend on $\tau$. Consequently, the polynomial $D(\tau)$ is not identically zero, and there exists some $\tau \in \mathbb{K}$ for which $D(\tau) \ne 0$. Thus, the new vectors also form a basis.

If $b = 0$, it suffices to shorten the first chain by one vector and form a new chain of length one by setting $\sigma = \xi \Theta^{a-1}$. In this case, the set of basis vectors remains entirely unchanged. 

Thus, the following transformation of chain lengths is permissible:
\begin{equation}\label{660}
(a,b)\mapsto (a-1,b+1) \quad \text{for} \quad a\geqslant b+2.
\end{equation}

Step 2.

Without loss of generality, we can assume that
$$
k_1\geqslant k_2 \geqslant \dots \geqslant k_r>0.
$$
Let us consider an initial tuple of chain lengths, padded with zeros:
$$
\lambda=(\underbrace{n,\ldots,n}_{s},
\underbrace{0,\ldots,0}_{r-s}).
$$
One needs to obtain  a tuple
$$
\mu=(k_1,\ldots,k_r).
$$

Due to the conditions \eqref{560} we have
\begin{equation}\label{670}
\sum_{i=1}^{j}k_i \leqslant\min\{jn,ns\} = \sum_{i=1}^{j}\lambda_i, \qquad j=1,\ldots,r.
\end{equation}

When $j=r$ the equality is achieved:
\begin{equation}\label{680}
\sum_{i=1}^{r}\lambda_i=\sum_{i=1}^{r}k_i=ns.
\end{equation}
Thus, the tuple $\lambda$ majorizes the tuple $\mu$ (in the sense that the inequalities \eqref{670} and the equality \eqref{680} hold).
In the case under consideration, the sequence of admissible transformations can be constructed directly.

Let $l_1, \ldots, l_r$ be the current lengths of the chains. Initially, they are equal to the components of the tuple $\lambda$. Until the current tuple matches the required one, we choose indices $i \leqslant s$ and $j > s$ for which
$$
l_i>k_i, \quad l_j<k_j.
$$
Such indices exist because the sums of the current and required lengths are equal, and the lengths of the first $s$ chains decrease only to the corresponding values $k_i$, while the lengths of the remaining chains increase only to the corresponding values $k_j$.

Due to the ordering of the numbers $k_i$ we have
$$
l_i\geqslant k_i+1\geqslant k_j+1 \geqslant l_j+2.
$$
By virtue of \eqref{660}, the transformation 
$$(l_i,l_j)\mapsto (l_{i}-1,l_{j}+1)$$
is permissible.
With each such transformation, the quantity
$$
\sum_{p=1}^s |l_p-k_p|
$$
decreases by two.
Therefore, after a finite number of transformations we obtain
$$
(l_1, \ldots, l_s) = (k_1, \ldots , k_s).
$$
Since each transformation preserves the basis property, there exists a basis of the form \eqref{600}. Lemma is proved. Q.E.D.

Since the pair $(F, G)$ is completely controllable, by the theorem on the Brunovsky canonical form (see, e.g., \cite[Chapter 3, Part 2, Section 3.4, D]{Antsaklis}), there exist nonsingular matrices
$P \in M_N(\mathbb{K})$, $U \in M_M(\mathbb{K})$, and a gain matrix $Q_0 \in M_{M,N}(\mathbb{K})$
such that
\begin{gather}\label{700}
P^{-1}(F+GQ_0)P= F_0, \\
\label{710}
P^{-1}GU=G_0,
\end{gather}
where
\begin{equation*}%\label{720}
F_0={\rm diag}(J_{k_1},\ldots,J_{k_r}),
\end{equation*}
and
\begin{equation*}
G_0=
\left[
\begin{array}{cccc|c}
\varepsilon_{k_1}&0&\cdots&0&0\\
0&\varepsilon_{k_2}&\cdots&0&0\\
\vdots&\vdots&\ddots&\vdots&\vdots\\
0&0&\cdots&\varepsilon_{k_r}&0
\end{array}
\right].
\end{equation*}
Here, $\varepsilon_k=[0,\ldots,0,1]^T\in\mathbb{K}^{k}$ is the last vector of the standard basis for the space $\mathbb{K}^{k}$. The last $M - r$ columns of the matrix $G_0$, if any, are zero columns.

Denote
\begin{equation*} %\label{740}
d_i=\sum_{j=1}^i k_j, \quad j=1,\ldots,r.
\end{equation*}
Then the non-zero elements of the matrix $G_0$ are located at positions
$(d_1,1)$, $(d_2,2)$, \ldots, $(d_r,r)$, and $(G_0)_{d_i,i}=1$. Therefore, using the gain matrix $R$, one can arbitrarily change the rows in the matrix $F_0+G_0R$ with numbers
$d_1$, $d_2$, \ldots, $d_r$, that is, the last rows of each of the chains of the Brunovsky canonical form.

\subsection{Constructing the matrices $Q$ and $S$}

Suppose condition \eqref{400} is satisfied. As established above, the positive controllability indices of the pair $(F,G)$ satisfy conditions \eqref{560}. 
By Lemma \ref{lem-1}, for an arbitrary matrix $\Theta$ of the form \eqref{0-170}, there exist row vectors \eqref{570} such that the matrix $T\in M_N(\mathbb{K})$, composed of the row vectors \eqref{600}, is non-singular: $\det T\ne 0$. Let us denote
\begin{equation*}%\label{750}
T_i=\left[\begin{matrix} \xi_i \\ \xi_i \Theta \\ \vdots \\ \xi_i\Theta^{k_i-1} \end{matrix} \right], \quad i=1,\ldots,r.
\end{equation*}
Then, 
$$
T=\left[\begin{matrix} T_1 \\ T_2 \\ \vdots \\ T_r \end{matrix} \right].
$$
Let's consider the product $T_i\Theta$. We have
$$
T_i\Theta=\left[\begin{matrix} \xi_i \Theta \\ \xi_i \Theta^2 \\ \vdots \\ \xi_i\Theta^{k_i} \end{matrix} \right].
$$
On the other hand, it follows from the definition of the matrix $J_{k_i}$ that
$$
J_{k_i}T_i= \left[\begin{matrix} \xi_i \Theta \\ \xi_i \Theta^2 \\ \vdots \\ \xi_i \Theta^{k_i-1} \\ 0 \end{matrix} \right],
$$
where, for $k_i=1$, the right-hand side consists only of a zero row.

Hence,
\begin{equation*}%\label{760}
T_i\Theta-J_{k_i}T_i=\varepsilon_{k_i} \xi_i \Theta^{k_i}.
\end{equation*}
Thus, the matrix $T\Theta - F_0 T$ has non-zero rows only at the positions
$k_1$, $k_1+k_2$, \ldots, $k_1+\cdots + k_r$. 

Due to the structure of the matrix $G_0$, there exists a matrix $H\in M_{M,N}(\mathbb{K})$ such that
\begin{equation}\label{770}
T\Theta - F_0 T = G_0 H.
\end{equation}
In particular, one can put
\begin{equation*}%\label{780}
H=\left[\begin{matrix} \xi_1 \Theta^{k_1} \\ \xi_2 \Theta^{k_2} \\ \vdots \\ \xi_r\Theta^{k_r} \\
O \end{matrix} \right],
\end{equation*}
where $O=0\in M_{(M-r),N}(\mathbb{K})$.
From equality \eqref{770}, we obtain
\begin{equation*}%\label{790}
T\Theta = F_0 T + G_0 H.
\end{equation*}
Multiplying both sides on the right by $T^{-1}$, we have
\begin{equation*}%\label{800}
T\Theta T^{-1}= F_0  + G_0 H T^{-1}.
\end{equation*}
Set
\begin{equation*}%\label{810}
R:=HT^{-1}.
\end{equation*}
Then,
\begin{equation}\label{820}
F_0+G_0 R = T\Theta T^{-1}.
\end{equation}
Consequently, the matrix of the closed-loop system in canonical coordinates is similar to the given matrix 
$\Theta$. It remains to return to the original coordinates. Substituting the equalities \eqref{700} and \eqref{710} into \eqref{820}, we obtain
$$
P^{-1}(F+GQ_0)P+P^{-1}GUR =T\Theta T^{-1}.
$$
From this, it follows 
$$
P^{-1}\big(F+G(Q_0+UR P^{-1})\big) P =T\Theta T^{-1}.
$$
Set
\begin{equation*}%\label{830}
Q:=Q_0+URP^{-1}.
\end{equation*}
Then,
$$
P^{-1} (F+GQ) P = T\Theta T^{-1}.
$$
Hence,
$$
F+GQ = PT \Theta T^{-1} P^{-1} = (PT) \Theta (PT)^{-1}.
$$
Since the matrices $P$ and $T$ are non-singular, the matrix $PT$ is also non-singular.
Thus, $F+GQ \sim \Theta$. Q.E.D.

\section{Proof of necessity}

Let us assume the opposite, that is,
\begin{equation*}%\label{1000}
{\rm rank}\,[G,FG,\ldots,F^{n-1}G]<N=ns.
\end{equation*}
Thus, there exists a row vector $\xi \in (\mathbb{K}^N)^T$, $\xi \neq 0$, such that the following equalities hold:
\begin{equation}\label{1010}
\xi G= \xi F G= \ldots =\xi F^{n-1}G = 0   \in (\mathbb{K}^M)^T.
\end{equation}
Let us consider the following matrix $\Theta_1$ of the form \eqref{0-170}:
\begin{equation*}%\label{1020}
\Theta_1=\left[\begin{matrix}
0&I_s&0&\cdots&0\\
0&0&I_s&\cdots&0\\
\vdots&\vdots&\vdots&\ddots&\vdots\\
0&0&0&\cdots&I_s\\
I_s&0&0&\cdots&0
\end{matrix}
\right].
\end{equation*}
By condition 2 of Theorem \ref{teo-1}, for this matrix there exists a matrix $Q_1\in M_{M,N}(\mathbb{K})$ such that $F+GQ_1 \sim \Theta_1$. Consequently, $(F+GQ_1)^n \sim \Theta_1^n$. But $\Theta_1^n=I_N$. Therefore,
\begin{equation}\label{1030}
(F+GQ_1)^n =I_N.
\end{equation}
Taking into account \eqref{1010}, we have
\begin{gather}
\notag
\xi(F+GQ_1)= \xi F, \\
\notag
\xi(F+GQ_1)^2= \xi F (F+GQ_1) = \xi F^2, \\
\notag
\ldots \ldots \ldots \ldots \ldots \ldots \ldots \ldots \ldots \ldots \ldots \ldots,\\
\label{1040}
\xi(F+GQ_1)^n= \xi F^{n-1} (F+GQ_1) = \xi F^n.
\end{gather}
From \eqref{1040} and \eqref{1030}, we get
\begin{equation} \label{1050}
\xi F^n = \xi.
\end{equation}
Now let us consider the following matrix $\Theta_2$ of the form \eqref{0-170}:
\begin{equation*} %\label{1120}
\Theta_2=\left[\begin{matrix}
0&I_s&0&\cdots&0\\
0&0&I_s&\cdots&0\\
\vdots&\vdots&\vdots&\ddots&\vdots\\
0&0&0&\cdots&I_s\\
0&0&0&\cdots&0
\end{matrix}
\right].
\end{equation*}
By condition 2 of Theorem \ref{teo-1}, for this matrix there exists a matrix $Q_2\in M_{M,N}(\mathbb{K})$ such that $F+GQ_2 \sim \Theta_2$.  Consequently, $(F+GQ_2)^n \sim \Theta_2^n$. But $\Theta_2^n=0\in M_N(\mathbb{K})$. Therefore,
\begin{equation}\label{1130}
(F+GQ_2)^n =0.
\end{equation}
Taking into account \eqref{1010}, we have
\begin{equation}\label{1140}
\xi(F+GQ_2)^n= \xi F^{n-1} (F+GQ_2) = \xi F^n.
\end{equation}
From \eqref{1140} and \eqref{1130}, we get
\begin{equation} \label{1150}
\xi F^n = 0.
\end{equation}
The equalities \eqref{1050} and \eqref{1150} yield a contradiction, since $\xi \ne 0$. Q.E.D.


\begin{thebibliography}{99}

\bibitem{Popov_1964}
Popov V. Hyperstability and optimality of automatic systems with several control functions, {\it Revue Roumaine des Sciences Techniques--Serie Electrotechnique et Energetique}, 1964, vol. 9, no. 4, pp.~629--690.

\bibitem{Wonham_1967}
Wonham W. On pole assignment in multi-input controllable linear systems, {\it IEEE Transactions on Automatic Control}, 1967, vol. 12, issue 6, pp. 660--665. \\
 https://doi.org/10.1109/tac.1967.1098739

\bibitem{Zaitsev-2024}
Zaitsev V.A. On arbitrary matrix coefficient assignment for the characteristic matrix polynomial of block matrix linear control systems, {\it Vestnik Udmurtskogo Universiteta. Matematika. Mekhanika. Komp'yuternye Nauki}, 2024, vol. 34, issue 3, pp. 339--358. \\
https://doi.org/10.35634/vm240303 

\bibitem{Zaitsev-Kim-2025}	
Zaitsev V., Kim I. Arbitrary matrix coefficient assignment for block matrix linear control systems by static output feedback, {\it arXiv:2509.03040 [math.OC]}, 2025. \\ https://doi.org/10.48550/arXiv.2509.03040
	
\bibitem{Leang_Shieh_1982}
Shieh L.,  Tsai Y. Transformations of a class of multivariable control systems to block companion forms,
\emph{IEEE Transactions on Automatic Control}, 1982, vol. 27, issue 1, pp. 199--203. \\ https://doi.org/10.1109/tac.1982.1102883

\bibitem{Leang_Shieh_1983}
Shieh L., Tsai Y., Yates R.
State-feedback decomposition of multivariable systems via block-pole placement,
\emph{IEEE Transactions on Automatic Control}, 1983, vol. 28, issue 8, pp. 850--852. \\ https://doi.org/10.1109/tac.1983.1103334

\bibitem{Leang_Shieh_1986}
Shieh L., Chang  F.,  McInnis B. The block partial fraction expansion of a matrix fraction description with repeated block poles, \emph{IEEE Transactions on Automatic Control}, 1986, vol. 31, issue 3, pp. 236--239. https://doi.org/10.1109/tac.1986.1104253

\bibitem{Leyva_Ramos_1991}
Leyva-Ramos J. A new method for block partial fraction expansion of matrix fraction descriptions, {\it IEEE Transactions on Automatic Control}, 1991, vol. 36, issue 12, pp. 1482--1485. \\ https://doi.org/10.1109/9.106166

\bibitem{Leang_Shieh_1985}
Shieh L., Mehio M., Yates R. Cascade decomposition and realization of multivariable systems via block-pole and block-zero placement, \emph{IEEE Transactions on Automatic Control}, 1985, vol.~30, issue 11, pp. 1109--1112. https://doi.org/10.1109/tac.1985.1103844

\bibitem{Shafai_1987}
Shafai B.
Design of state feedback for large-scale multivariable systems, {\it
IEEE Transactions on Automatic Control}, 1987, vol. 32, issue 8, pp. 732--735. \\
https://doi.org/10.1109/tac.1987.1104695

\bibitem{Shafai_1988}
Shafai B.,  Bhattacharyya S. An algorithm for pole assignment in high order multivariable systems,
\emph{IEEE Transactions on Automatic Control}, 1988, vol. 33, issue 9, pp. 870--876. \\
https://doi.org/10.1109/9.1320


\bibitem{Yaici_2014}
Yaici M., Hariche K. On eigenstructure assignment using block poles placement, {\it European Journal of Control}, 2014, vol. 20, issue 5, pp. 217--226.
https://doi.org/10.1016/j.ejcon.2014.05.003

\bibitem{Hinkkanen_2015}
Hinkkanen M., Awan H., Qu Z., Tuovinen T.,  Briz F. Current control for synchronous motor drives: direct discrete-time pole-placement design, {\it IEEE Transactions on Industry Applications}, 2015, vol. 52, issue 2, pp. 1530--1541.
https://doi.org/10.1109/tia.2015.2495288

\bibitem{Nail_2018}
Nail B., Kouzou A., Hafaifa A. Robust block roots assignment in linear discrete-time sliding mode control for a class of multivariable system: gas turbine power plant application, {\it Transactions of the Institute of Measurement and Control},  2018, vol. 41, issue 5, pp. 1216--1232. \\
https://doi.org/10.1177/0142331218774615

\bibitem{Bekhiti-2025}
Bekhiti B., Hariche K.,  Zaitsev V., Duan G.R., Sharkawy A.-N. The algebraic theory of operator matrix polynomials with applications to aeroelasticity in flight dynamics and control, {\it Mathematical and Computational Applications},  2025, vol. 30, no. 6, p. 131. \\
https://doi.org/10.3390/mca30060131

\bibitem{Zaitsev_2021}
Zaitsev V., Kim I. Matrix eigenvalue spectrum assignment for linear control systems by static output feedback, {\it Linear Algebra and its Applications}, 2021, vol. 613, pp. 115--150.\\ https://doi.org/10.1016/j.laa.2020.12.017

\bibitem{Zaitsev-JMS-2025}
Zaitsev V., Kim I. Problem of matrix coefficient assignment for block matrix linear control systems, {\it Journal of Mathematical Sciences}, 2025, vol. 295, no. 3, pp. 365--373. \\ https://doi.org/10.1007/s10958-025-08175-4

\bibitem{Zaitsev-vestnik-2025}
Zaitsev V.A., Kim I.G. Arbitrary matrix coefficient assignment for block matrix bilinear control systems in the Frobenius form, {\it Vestnik Udmurtskogo Universiteta. Matematika. Mekhanika. Komp'yuternye Nauki}, 2025, vol. 35, issue 3, pp. 356--379.  https://doi.org/10.35634/vm250302 

\bibitem{Zaitsev-imi-2025}
Zaitsev V.A., Kim I.G. Arbitrary matrix coefficient assignment for block matrix bilinear control systems in the Hessenberg form, {\it Izvestiya Instituta Matematiki i Informatiki Udmurtskogo Gosudarstvennogo Universiteta}, 2025, vol. 66, pp. 44--59. \\
https://doi.org/10.35634/2226-3594-2025-66-04

\bibitem{Antsaklis}
Antsaklis P.J., Michel A.N. {\it Linear Systems}, Birkh\"{a}user, 2006.





\end{thebibliography}
\end{document}